\documentclass[conference]{style/IEEEtran/IEEEtran2}
\ifCLASSINFOpdf
\usepackage[pdftex]{graphicx}
\graphicspath{{../figs/}}
\DeclareGraphicsExtensions{.pdf,.jpeg,.png}
\else
\fi
\usepackage{amsmath,amssymb,amsthm}
\newtheorem{definition}{Definition}
\newtheorem{theorem}{Theorem}

\usepackage[caption=false,font=normalsize,labelfont=sf,textfont=sf]{subfig}
\usepackage{url}

\usepackage{cleveref}

\crefformat{equation}{\textnormal{Eq. #2#1#3}}
\crefrangeformat{equation}{\textnormal{Eqs. #3#1#4 - #5#2#6}}
\crefmultiformat{equation}{\textnormal{Eqs. #2#1#3}}{ and #2#1#3}{, #2#1#3}{ and #2#1#3}

\crefformat{figure}{Fig. #2#1#3}
\crefrangeformat{figure}{Figs. #3#1#4 - #5#2#6}
\crefmultiformat{figure}{Figs. #2#1#3}{ and #2#1#3}{, #2#1#3}{ and #2#1#3}

\crefformat{table}{Table #2#1#3}
\crefrangeformat{table}{Tables #3#1#4 - #5#2#6}
\crefmultiformat{table}{Tables #2#1#3}{ and #2#1#3}{, #2#1#3}{ and #2#1#3}

\crefformat{section}{Section #2#1#3}
\crefrangeformat{section}{Sections #3#1#4 - #5#2#6}
\crefmultiformat{section}{Sections #2#1#3}{ and #2#1#3}{, #2#1#3}{ and #2#1#3}

\crefformat{definition}{Definition #2#1#3}
\crefrangeformat{definition}{Definitions #3#1#4 - #5#2#6}
\crefmultiformat{deff}{Definitions #2#1#3}{ and #2#1#3}{, #2#1#3}{ and #2#1#3}

\crefformat{theorem}{Theorem #2#1#3}
\crefrangeformat{theorem}{Theorems #3#1#4 - #5#2#6}
\crefmultiformat{theorem}{Theorems #2#1#3}{ and #2#1#3}{, #2#1#3}{ and #2#1#3}

\usepackage{xcolor}
\usepackage{comment}

\begin{document}
%
\title{Network traffic modeled on\\ path dependent queues}

\author{
\IEEEauthorblockN{Gabriel Pena}
\IEEEauthorblockA{Universidad de Buenos Aires.\\ Facultad de Ingeniería. \\
Buenos Aires, Argentina. \\
Universidad Nacional de \\Tres de Febrero.\\
Departamento de \\Ciencia y Tecnología.\\
Caseros, Buenos Aires, Argentina.\\
Email: gpena@untref.edu.ar}
\and
\IEEEauthorblockN{Néstor Rubén Barraza}
\IEEEauthorblockA{Universidad de Buenos Aires.\\ Facultad de Ingeniería. \\
Buenos Aires, Argentina. \\
Universidad Nacional de \\Tres de Febrero.\\
Departamento de \\Ciencia y Tecnología.\\
Caseros, Buenos Aires, Argentina.\\
Email: nbarraza@untref.edu.ar}
\and
\IEEEauthorblockN{Juliana Gambini}
\IEEEauthorblockA{CIDIA Universidad Nacional de \\ Hurlingham. Buenos Aires, Argentina.\\
Universidad Nacional de \\Tres de Febrero.\\
Departamento de \\Ciencia y Tecnología.\\
Caseros, Buenos Aires, Argentina.\\
CPSI - Universidad \\ Tecnológica Nacional.\\
Email: jgambini@untref.edu.ar}
}


%


\maketitle

\begin{center}
\begin{minipage}{0.96\columnwidth}
\footnotesize
\textit{Published in:} G. Pena, N. R. Barraza, and J. Gambini, ``Network traffic modeled on path dependent queues,'' in \textit{2023 XX Workshop on Information Processing and Control (RPIC)}, 2023, pp. 1--6. DOI: \url{https://doi.org/10.1109/RPIC59053.2023.10530742}.

\vspace{2pt}
\copyright\ 2023 IEEE. Personal use of this material is permitted. Permission from IEEE must be obtained for all other uses, in any current or future media, including reprinting/republishing this material for advertising or promotional purposes, creating new collective works, for resale or redistribution to servers or lists, or reuse of any copyrighted component of this work in other works.
\end{minipage}
\end{center}

\begin{abstract}
Network traffic modeled as queues where the probability of a new entry depends on the history of the arrival process is analyzed. Based on this characteristic, we propose to use the generalized Polya stochastic processes (GPPs). The theoretical background of such type of queue is reviewed and the heavy-tailed epochs property is shown to hold for the arrival rates we consider. The probability of instability or congestion for the GPP/M/1 and GPP/GPP/1 queues is analyzed from simulations. The results agree with theoretical results for the Polya process, and show interesting similarities and differences when a recently proposed arrival rate distinct from that of Polya is used. Simulation results and possible further directions are discussed.
\end{abstract}

%
\IEEEpeerreviewmaketitle

\section{Introduction}

The topic of modeling network traffic has been the object of many investigations since the early days of telegraphic and telephonic networks. Mainly due to the contributions of Erlang \cite{ErlangTelephone}, a consistent and reliable model (the $M/M/1$ Poisson-Poisson queue) was able to solve the problem of describing the long term behaviour of telephonic networks. Since human communications do not follow a constant behavior but sudden intense short periods marked by important events instead, it was demonstrated that the Poisson queues are not suitable to model modern traffic, \cite{ChenTrafficModels,LopezBenitezTrafficModels,MajumdarPoissonessOfTraffic,ClavierExperimentalHeavyTailedIOT}. Other situations where the usual Poisson process fails arise in contexts such as the Internet of Things and Industry 4.0, where unexpected signals may come out caused by alarms or control devices. Finding accurate mathematical models is an important branch in communications due to the necessity of predicting congestion or traffic peaks in order to avoid packet loss and to design high quality reliable networks. New models were introduced in order to model those kind of phenomena, involving heavy-tailed distributions, path dependence and self-similarity \cite{ResnickHeavyTails,ErramilliSelfSimilarTraffic}. However, most of those were shown to be either inadequate or too complex. To reckon with this kind of difficulties, we propose to consider queues based on Generalized Polya Processes (GPPs), which have been introduced by Konno \cite{konno2010exact} and thoroughly studied in the recent years \cite{cha_2014,badia_extensions_gpp,fendick_whitt_2021,fendick_whitt_2022}. These processes are capable of describing very general queues by properly choosing the functional form of the arrival rate. They can also exhibit the heavy tail and long range dependence properties and are suitable to model contagion, two characteristics present in modern communication networks. The contagion phenomenon is useful, for instance, to model the bursty behavior of self similar traffic. Since GPPs are mathematically tractable, we consider they are a novel, interesting approach for the description of network traffic. In this paper we present and discuss the theoretical background concerning queues with GPP arrivals and its implication on network modeling. We mainly focus on the possibility of exploding, i.e., of the queue size increasing too rapidly to be handled, which implies a network congestion. Since besides the theory it is necessary to deal with practical implications, the discussion is further complemented by simulations, a useful tool for queues which are too complex as to derive a direct theoretical result.

This paper unfolds as follows. In \cref{GeneralizedPolyaProcesses} the Generalized Polya Processes are explained. \cref{queuemodels} presents the properties of queue models with GPP arrivals and an independent service process. \cref{simulations} is dedicated to show experimental results from simulations. Finally, we conclude the article in \cref{conclusions}.

\section{Generalized Polya Processes}
\label{GeneralizedPolyaProcesses}

Generalized Polya processes are a special class of Markovian counting stochastic processes that arise as a natural generalization of the classic Polya-Lundberg process \cite{lundberg1964random}. Recent works, including Konno \cite{konno2010exact}, Cha \cite{cha_2014}, Badía \textit{et al.} \cite{badia_extensions_gpp} and Fendick and Whitt \cite{fendick_whitt_2021,fendick_whitt_2022} provide a thorough mathematical background concerning these processes. We will restate here the fundamental definitions and some results that give useful interpretations of our work. In the following, we will adopt Fendick and Whitt's notation.

\begin{definition}[Generalized Polya process]\label{def_gpp}
    A counting process $N(t)$ ($t > 0$) is called a generalized Polya process (GPP) with parameter triple $(\kappa(t), \gamma, \beta)$ if it satisfies $N(0)=0$ and its stochastic intensity function is given by:
    \begin{align*}
        \lambda^*(t|\mathcal{H}_t) &\equiv \lim\limits_{\Delta t \to 0}\frac{P[N(t, t + \Delta t) = 1 | \mathcal{H}_t]}{\Delta t} \\ &\equiv (\gamma N(t-) + \beta) \kappa(t),
    \end{align*}
    where $\gamma, \beta > 0$ and $\kappa(t)$ is some positive integrable function, and $\mathcal{H}_t$ denotes the set of internal histories of the process.
\end{definition}

The condition $N(0)=0$ is necessary for the definition, but can be easily avoided by using the restarting property of the GPP (see \cite{cha_2014} and \cite{fendick_whitt_2022}), meaning that conditioning on some initial population size leads to another GPP. The condition $\gamma > 0$ is relaxed by some authors, including Cha \cite{cha_2014} to include the well-known nonhomogeneous Poisson processes (NHPP) among the GPP as the special case $\gamma = 0$, but since there are a couple of formulae that do not hold in this case, we will adopt the strict condition $\gamma > 0$ as Fendick and Whitt do. The notation $\lambda^*(t|\mathcal{H}_t)$ indicates that the intensity is conditioned on the internal histories of the process;  on the following we will omit this and write it as $\lambda^*_k(t) = (\gamma k + \beta)\kappa(t)$, where $k=N(t)$ is the internal state of the process.

Alternatively, the GPP can be regarded as a special case of the larger family of nonhomogeneous birth processes (NHBPs) \cite{klugman,CSFEpidemiologia, PenaMorenoBarraza2022}. Both definitions are equivalent.

The theory of GPPs include closed formulae for the probability mass function (pmf) and the mean value function, which we state next.

\begin{theorem}[Transition probability of a GPP]\label{teo_gpp_pmf}
    Let $N(t)$ be a GPP as in \cref{def_gpp}. Then the transition probability mass function for any increment is given by
    \begin{equation}\label{gpp_pmf}
        p_{k,k+n}(s,t) = B(k,n) \left[ e^{-\gamma K(s,t)} \right]^{\frac{\beta}{\gamma} + k}\left[ 1 - e^{-\gamma K(s,t)} \right]^n,
    \end{equation}
    where $K(s,t)=\int_s^t \kappa(x)dx$ and $B(k,n)$ is the binomial coefficient
    \begin{equation*}
        B(k,n) = \binom{\frac{\beta}{\gamma} + k + n - 1}{n}
    \end{equation*}
    defined as $\binom{x}{n} = \frac{x(x-1)\cdots(x-n+1)}{n!}$ 
    for any $x\in\mathbb{R}$ and $n\in\mathbb{N}$ such that $x > n$.
\end{theorem}

The proof can be found in \cite{klugman}. Substituting $s=0$ and $k=0$ yields the formula for the marginal pmf $P_n(t) = p_{0,0+n}(0,t)$, which is also obtained in \cite{cha_2014} by a different procedure. Notice that if the fraction $\beta/\gamma$ is some positive integer, the formula given by \cref{gpp_pmf} is that of a negative binomial distribution.

\cref{gpp_pmf} shows clearly that the GPPs in general fail to have independent increments, which entails an interesting consequence: GPPs are path dependant. This, in turn, means that GPPs do not have asymptotic loss of memory (ALOM), which means that the influence of initial conditions persists in time. Most GPPs do not have stationary increments either. See \cite{fendick_whitt_2022} and references therein for more details concerning ergodicity and other interesting theoretical topics regarding GPPs. 

\begin{theorem}[Mean value function]\label{gpp_mvf}
    Let $N(t)$ be a GPP as in \cref{def_gpp}. The mean value function (mvf), is given by:
    \begin{equation}\label{mean_gpp}
        \mu(t) = E[N(t)] = \frac{\beta}{\gamma}\left[ e^{\gamma K(t)} - 1 \right], 
    \end{equation}
    for $t \geq 0$, where $K(t)=\int_0^t \kappa(x)dx$.
\end{theorem}
If $\frac{\beta}{\gamma}$ is a positive integer, then \cref{mean_gpp} also reduces to the correspondent formula for the mean of a negative binomial distribution. Notice also that none of these expressions are valid if $\gamma = 0$, hence the need of that restriction. An elegant demonstration of \cref{gpp_mvf}, which also provides other interesting results such as formulae for the second order moments of a GPP, can be found in \cite{fendick_whitt_2022}.

More interesting considerations arise when looking at the epochs of the GPP. The following is an extremely important property that comes from the theory of NHBPs, which we will state for the special case of a GPP.

\begin{theorem}[Conditional epoch of the next arrival]\label{teo_conditional}
    Let $N(t)$ be a GPP as in \cref{def_gpp} and let $T_k$ be a the epoch of the $k-$th event ($k=0,1,\dots$ with the convention $T_0 = 0$). Assume we know that $N(s)=k$. Then we have the following conditional density for $T_{k+1}$:
    \begin{equation}\label{gpp_conditional_next}
        f_{T_{k+1}}(t | N(s)=k) = \frac{\lambda^*_k(t)e^{-\Lambda_k(s,t)}}{1 - \lim\limits_{x\to\infty} e^{-\Lambda_k(s,x)}},
    \end{equation}
    where $\Lambda_k(s,t) = \int_s^t \lambda_k^*(x)dx = (\beta + \gamma k) K(s, t)$.
\end{theorem}

\begin{proof}
    The proof can be straightforwardly obtained as a generalization of that given in Appendix C of \cite{CSFEpidemiologia}, by conditioning on the state $N(s)=k$ at time $s$ instead on the exact time instant in which the $k-$th event has occurred.
    
    In general, depending on the form of $\kappa(t)$, the random variable $T_{k+1}$ may take an infinite value, i.e., the $k+1$-th event may never occur. Let us agree on the convention $f_{T_{k+1}}(t) = P(T_{k+1} \leq t | T_{k+1} < \infty)$, this is, we will compute the distribution under the assumption that the $k+1$-th event will certainly happen (which is the only case with practical interest). Thus, the distribution function is:
    \begin{align*}
        &P(T_{k+1} \leq t | N(s)=k, T_{k+1} < \infty) = \\
        =&\frac{P(T_{k+n} \leq t \;\cap\; T_{k+n} < \infty | N(s)=k)}{P(T_{k+1} < \infty | N(s)=k)} \\
        =& \frac{1 - P(T_{k+n} > k | N(s) = k)}{1 - P(T_{k+1} = \infty | N(s)=k)} \\
        =& \frac{1 - P[N(t) - N(s) = 0]}{1 - \lim\limits_{x\to\infty} P[N(x) - N(s)=0]}.
    \end{align*}
    From \cref{gpp_pmf} it follows that $P[N(t) - N(s)=0] = p_{k,k}(s,t) = e^{-\Lambda_k(s,t)}$. Differentiation yields \cref{gpp_conditional_next}.
\end{proof}

A similar result holds for the conditional probability density of any epoch:
\begin{theorem}[Conditional density of any epoch]\label{teo_conditional_any}
    Take the same assumptions as in \cref{teo_conditional}. The conditional density of any epoch $T_n$, $n > k$, is given by:
    \begin{equation}\label{gpp_conditional_epochs}
        f_{T_n}(t | N(s) = k) = \frac{\lambda^*_{k+n-1}(t) p_{k,k+n-1}(s,t)}{1 - \sum_{r=0}^{n-1} \lim\limits_{x\to\infty} p_{k,k+r}(s,x)}.
    \end{equation}
\end{theorem}

The proof follows the same arguments and was presented in \cite{Pena2022MeasuringCS}. The fact that $P(T_{k+1} = \infty)$ is not necessarily zero is usually omitted in the literature, or avoided by imposing additional restrictions within the definition, as it is done in Proposition 5 of \cite{badia_extensions_gpp} in the context of Extended Polya Processes (a larger family which allows more general intensity functions). These authors' formula for the epochs requires the assumption $\lim\limits_{t\to\infty} K(t) = \infty$. Notice that this assumption would make the denominators of \cref{gpp_conditional_next,gpp_conditional_epochs} to equal 1, and become equivalent to that of Badía \textit{et al.} \cite{badia_extensions_gpp} for the case of a GPP.

In this work, we focus the attention on two particular processes: the Polya-Lundberg process (usually known as an ordinary Polya, or just a Polya process) and the BPM process. The Polya process is a classical result \cite{lundberg1964random, PolyaLundberg} that can be obtained as an asymptotic limit of the contagious Polya urn model, see \cite{Feller1}. The BPM model has been proved to be useful in practical applications, as shown in several previous works \cite{PenaBarrazaAnand2020,PenaBarrazaJAIIO2020,CSFEpidemiologia,maci2021-covid19,PenaMorenoBarraza2022,Pena2022MeasuringCS}. \cref{tab_polya_bpm} shows the stochastic intensity and mean value functions of each process.

\begin{table}[!t]
    \renewcommand{\arraystretch}{2.0}
    \caption{Polya and GPP processes.}
    \label{tab_polya_bpm}
    \centering
    \begin{tabular}{|r|c|c|}
        \hline
        Process & Intensity & Mean value \\
        \hline
        Polya & $\frac{\beta + \gamma k}{1 + \gamma t}$ & $\beta t$\\
        \hline
        BPM & $\frac{\beta + \gamma k}{1 + \beta t}$ & $\frac{\beta}{\gamma}\left[(1 + \beta t)^{\frac{\gamma}{\beta}} - 1 \right]$ \\ 
        \hline
    \end{tabular}
\end{table}

The following result is strongly entangled with path dependence. There exist GPPs with heavy-tailed epochs, i.e., where the $T_n$ decays slower than any exponential. We give a sufficient condition for this to happen.

\begin{theorem}[GPP epochs with heavy tails]\label{teo_cola_pesada}
    Let $T_n$ be random variables denoting the epochs of a GPP with intensity function $\lambda^*_k(t) = (\beta + \gamma k)\kappa(t)$. Then every epoch has a heavy-tailed distribution if $\kappa(t)$ and $K(t)$ (as defined in \cref{teo_gpp_pmf}) satisfy the following conditions:
    \begin{enumerate}
        \item $\lim\limits_{t\to\infty} K(t) = \infty$.
        \item There exist constants $\alpha > 0$ and $c \in \mathbb{R}$ such that $\kappa(t)e^{-\beta K(t)} \sim c t^{-(\alpha + 1)}$.
    \end{enumerate}
    The notation $\sim$ means asymptotic equivalence, namely:
    \begin{equation*}
        f(x) \sim g(x) \iff \lim\limits_{x\to\infty} f(x)/g(x) = 1.
    \end{equation*}
\end{theorem}

\begin{proof}
    More precisely, we will show that the epochs of such a GPP obey a power law distribution These are a subset of heavy-tailed distributions whose tails decay as follows:
    \begin{equation*}
        P(X > x) \sim cx^{-\alpha}, \qquad c\in\mathbb{R}, \alpha > 0.
    \end{equation*}
    From \cref{teo_conditional_any} with the initial conditions $N(s)=0$ we can obtain the distribution of the epochs $T_n$ conditioned on knowledge of the population at some initial time $s$. From the condition 1), we know the denominator of \cref{gpp_conditional_epochs}
    equals 1. We begin the calculation obtaining $p_{0,n-1}(s,t)$ from \cref{gpp_pmf}:
    \begin{align*}
        &p_{0,n-1}(s,t) =\\ 
        =&B(0,n-1) e^{-\beta[K(t) - K(s)]} \left[ 1 - e^{-\gamma [K(t) - K(s)]} \right]^{n-1} .
    \end{align*}
    Plugging this into \cref{gpp_conditional_epochs} yields:
    \begin{align*}
        f_{T_n}(t) &= [\beta + \gamma(n-1)]B(0, n-1) e^{\beta K(s)} \times \\
        &\times \kappa(t) e^{-\beta K(t)}\left[ 1 - e^{-\gamma [K(t) - K(s)]} \right]^{n-1} \\
        &= C(s,n) \kappa(t) e^{-\beta K(t)} \left[ 1 - e^{-\gamma [K(t) - K(s)]} \right]^{n-1}
    \end{align*}
    where $C(s,n) = [\beta + \gamma (n-1)]B(0,n-1)e^{\beta K(s)}$ is, for any fixed set of parameters, a factor that does not depend on $t$. Since from condition 2), the limits of $\kappa(t)e^{-\beta K(t)} $ and the factor between brackets are finite, the limit of the product is the product of the limits. Condition 1) also ensures that, for large values of $t$, the factor between brackets will tend to 1, which means:
    \begin{equation*}
        f_{T_n}(t) \approx C(s,n) \kappa(t) e^{-\beta K(t)}
    \end{equation*}
    for large values of $t$. By condition 2) this is asymptotically equivalent to $ct^{-(\alpha +1)}$. Hence the tail of the distribution, which is the right-side area under $f_{T_n}$, decays as $t^{-\alpha}$, as desired.   
\end{proof}

This shows that both the Polya and BPM processes, which satisfy the requirements of \cref{teo_cola_pesada}, have heavy-tailed epochs no matter the choice of parameters. An immediate corollary of \cref{teo_cola_pesada} is that $E[T_n]$ diverges if $\alpha < 1$, which is one of the many issues regarding heavy-tailed distributions (in fact, it is easy to prove that if $\alpha \leq m$, then all moments of order $m$ or higher are infinite). As an example, notice that the Polya epochs have an infinite mean value if $\beta/\gamma \leq 1$, and the BPM epochs have an infinite mean value for any choice of the parameters.
Heavy tailed distributions play an important role in many branches of applied probability and engineering; for example, their presence on solid state physics phenomena has been pointed out in \cite{transporte-dispersivo}. Taking this property of GPPs into account may extend the frame of application of these processes. It is known that heavy-tailed epochs  implies self-similarity, and is consistent with the behaviour observed in networks (see \cite{ErramilliSelfSimilarTraffic,ResnickHeavyTails,ChenTrafficModels}). This is one of the reasons that motivates our attempt to model network traffic on generalized Polya processes.

\section{$GPP/M/1$ and $GPP/GPP/1$ queue models}
\label{queuemodels}


In this work, we will explore some of the queues studied in \cite{fendick_whitt_2021,fendick_whitt_2022}, which involve GPP arrivals, services or both, having the stochastic intensity (the rate at which events occur) depending on $k$, the state of the system, revealing this way the mentioned path dependence property. We will focus our attention on a special class of queues, namely independent queues. These are queues where the arrival process $N(t)$ and the service process $S(t)$ are entirely independent. Moreover, their intensities $\lambda^*_k(t)$ may depend on their internal state $k$, which is different to what happens in a classical birth-death queue, where the internal state of both arrival and service processes is the size of the queue.

An important matter concerning these queues is stability. A queue is said to be stable if its average size $Q(t)$ does not diverge, i.e., if it remains bounded as $t$ approaches infinity. Stability is a crucial factor to be considered, since an unstable queue will eventually lead to congestion and server saturation. The issue of whether a queue is or is not stable is closely related to the study of its limit distribution \cite{whitt_limits}. For example, if the arrival rate is smaller than the service rate the $M/M/1$ queue is stable and the limiting queue size distribution is a geometric r.v. as it is well known, see for instance \cite{GrossQueuingTheory}. 

Recently, Fendick and Whitt \cite{fendick_whitt_2021,fendick_whitt_2022} have made quite interesting observations regarding stability of queues involving GPPs. In particular, Theorem 2 and Corollary 7 of \cite{fendick_whitt_2021} state that for a queue with Polya arrivals there exist a positive probability of the queue size converging to a limiting distribution, which depends on the arrival process, and a positive probability of the queue being unstable. More precisely:

\begin{theorem}[Stability of a $P/G/1$ queue]\label{teo_pg1}
    Consider a one-server queue with Polya arrivals and assume the service times are independent and identically distributed (iid) with mean one. Let $Q(t)$ denote the queue size Then:
    \begin{equation*}
        P\left( Q(t) \underset{t\to\infty}{\longrightarrow} \infty \right) = P[L(\beta, \gamma) = 1],
    \end{equation*}
    where $\beta$ and $\gamma$ are the Polya parameters and $L(\beta, \gamma)$ is a Gamma random variable with shape $\beta/\gamma$ and rate $1/\gamma$.
\end{theorem}

The proof of \cref{teo_pg1} follows from a general result on the limit behaviour of the Polya process and can be found in \cite{fendick_whitt_2021}. 
This result is obtained for a rather special set up (the $P/G/1$ queue) but shows clearly that whenever GPPs are involved, stability will become a delicate matter, because there is no easy way to predict (in general) if the queue will be stable or unstable. We explore this thoroughly in our simulations. It should not be overlooked that all results from queuing theory regarding steady-state distributions and metrics are not valid if the queue is unstable, i.e., it only holds \textit{conditionally} (given that the queue size did not diverge). 
This includes Little's Law, as pointed out in \cite{fendick_whitt_2021}, and the Pollaczek-Khintchine formula, whose general validity is also refuted there as opposite to the result shown in \cite{Mirtchev2017}. 

There is yet another result of remarkable interest in \cite{fendick_whitt_2021} concerning stability, namely the description of a set up to enforce stability in a $GPP/GPP/1$ queue. The main idea is to use an adaptive service policy to compensate exactly for the increase in the arrival rate that comes from contagion. Intuitively, this can be thought as ``should customers come more and more quickly, then serve more and more quickly with the same pace and the queue will not grow''. In this setting, the state of both the arrival and service process is the cumulative number of arrivals. This means that services will tend to grow as cumulative arrivals do, which is an extremely strict condition. The authors show that in this extreme scenario the adaptive service will force the queue to behave exactly like a $M/M/1$ queue on the long run. This in turn guarantees stability. We will explore this kind of service policies in future works.

\section{Simulations}
\label{simulations}

This section is dedicated to show experimental results from simulations of queues with GPP arrivals. In this work we will consider independent queues. \cref{teo_pg1} shows that, in general, queues with GPP arrivals and independent services are not always stable. We performed a set of simulations with either the Polya or the BPM as the arrival process. Our goal was to estimate the proportion of stable queues in a fixed setup. First, we fix a sample size $n$, a total amount of time $T$, an arrival process and a service process (with their respective parameters fixed). Then, we generate successive epochs of events (arrivals and services) up to $T$. Then, the queue sample path is computed by keeping track of a counter (the queue size), increasing it at arrival epochs and decreasing it at service epochs (making sure the queue was not empty before the decrement). Lastly, we decide by a pertinent criterion if each queue is stable or unstable. This procedure generates a sample of $n$ queues labeled as stable or unstable. Note that this simulation procedure would not work to generate birth-death or adaptive queues, because in those cases the arrivals and services have the same internal state and hence cannot be generated separately. The method to simulate these queues is slightly different, but since those will be left for future works, they will not be discussed in this paper.

\begin{figure*}[!t]
    \centering
    \subfloat[\centering$Polya(\gamma, \beta)$ arrivals, $Pois(1)$ services]{\includegraphics[width=2.25in]{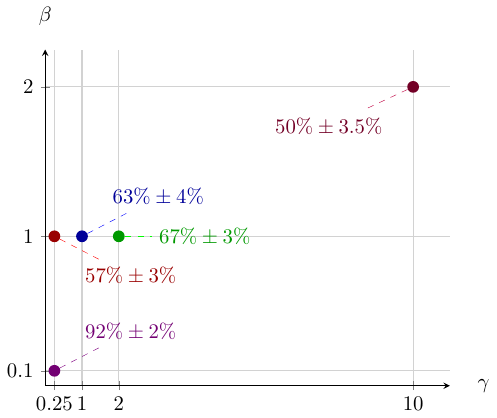}
    \label{fig_polya_poisson}
    }
    \subfloat[\centering$BPM(\gamma, \beta)$ arrivals, $Pois(1)$ services]{\includegraphics[width=2.25in]{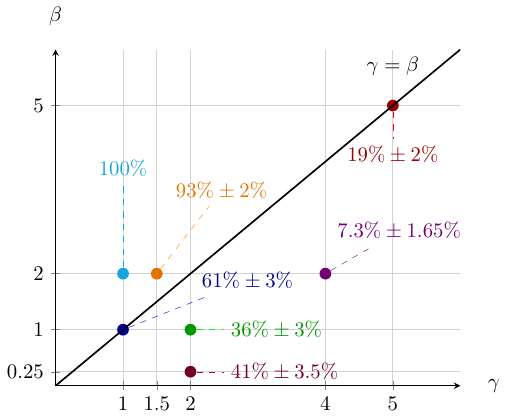}
    \label{fig_bpm_poisson}
    }
    \subfloat[\centering$BPM(\gamma, \beta)$ arrivals, $Polya(\gamma, \beta)$ services]{\includegraphics[width=2.25in]{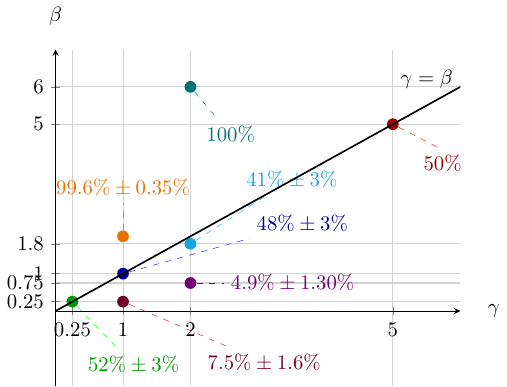}
    \label{fig_bpm_polya}
    }
    \caption{Proportion of stable queues in a setup with $GPP$ arrivals for different selection of parameters of the arrival process, with a $95\%$ confidence interval, on  samples of $1000$ queues.}
    \label{fig_sim}
\end{figure*}

Since all queues were independently generated, this can be regarded as a Bernoulli sample, from which we estimate the proportion of stable/unstable queues along with a corresponding a confidence interval by the straightforward parametric approach. There are two key points in this experiment, which we will describe thoroughly. The first of these is the way of obtaining the ``successive epochs of events''. To achieve this, we employ the Monte Carlo inverse transform method to generate random numbers according to the distribution function we found in the proof of \cref{teo_conditional}. The second critical point is how to decide if a queue is stable or unstable by looking at the simulated sample path. There is no standard way to do this, and the usable methods are very dependant on the particular set up of the queue. Thus we used different methods depending on the chosen arrival process. If the arrivals are Polya, then for any unstable queue, the services will never be enough to compensate for the growing arrivals, and eventually the arrival process will dominate. Hence we can expect the sample path to approximate that of a pure Polya process, which is roughly a straight line. We then performed a linear regression on the sample path of the queue and computed the $R^2$ goodness of fit coefficient. Small values of $R^2$ indicate that there is no line that fits the sample path properly, which means that the curve is not similar to a Polya sample path. Thus we mark these curves as stable. On the other hand, if the $R^2$ is close to 1, it means that the linear fit was pretty good, and we interpret this as the queue being mostly Polya, thus we mark it as unstable. If on the other hand, the arrivals are BPM, three different cases can occur for different selections of parameters (see \cite{CSFEpidemiologia,PenaMorenoBarraza2022} for details), namely accelerated, linear and sublinear growth. If the BPM arrival process has linear growth, it behaves very similarly as the Polya, so we use the same decision method. If the BPM process has an increasing growth rate, or an accelerated growth (a concave up mean value curve), then the linear regression method cannot be applied because the unstable sample path will tend to have increasing concave up shapes. However, this accelerated growth behaviour implies that when a queue results to be unstable, it grows extremely fast to enormous sizes, and thus the final size of the queue becomes a good indicator of stability (of course, a threshold had to be carefully chosen to define which queue sizes are considered to indicate stability). It is important to remark that the size of the queue was not a good indicator for queues with Polya arrivals nor queues with linear BPM arrivals (more precisely, K-Means algorithm over the final queue sizes was completely unable to correctly classify the samples according to this criterion). Finally, for sublinear BPM curves, the final size is also a good indicator because the arrivals grow so slowly that most service policies tend to be enough to compensate, so the final sizes tend to be extremely small (in fact, almost every queue with this type of arrival process resulted to be stable). The Python code written for the purpose of these simulations is open-source and can be found at \cite{penagithub-nhbpgen}. 

\cref{fig_sim} shows the proportion of stable queues in several experiments performed on three different setups: the first with Polya arrivals and Poisson services (\cref{fig_polya_poisson}), the second with BPM arrivals and Poisson services (\cref{fig_bpm_poisson}) and the last one with BPM arrivals and Polya services (\cref{fig_bpm_polya}) both with the same parameter tuple. In these figures, the values of $\gamma$ and $\beta$ are represented on the horizontal and vertical axes respectively. 

\begin{itemize}
    \item Setup I: Polya arrivals and Poisson services (\cref{fig_polya_poisson}). Five different parameter values are shown,  four of them match the proportion predicted by Fendick's theoretical result (\cref{teo_pg1}),  the only exception is the case $\gamma=10$; for all of these,  $T=1000$ time units were simulated.
    \item Setup II: BPM arrivals and Poisson services (\cref{fig_bpm_poisson}). The selection of parameters covers three possible cases: the points along the line $\gamma = \beta$ (thick black line) corresponding to linear BPM processes; the points located under the line correspond to those where $\gamma/\beta > 1$, i.e., BPMs with an increasing growth rate; and lastly, the two points above the line correspond to sublinear BPMs with a decreasing growth rate. For the linear BPM experiments, when the values of $\gamma$ are small (such as the $(1,1)$ point) the queue behaves similar to a Polya arrival process; however, if $\gamma$ is large the growth tends to be faster, which results in a smaller proportion of stable queues. For increasing growth rate BPMs (points under the black line), the proportion decreases quickly as the ratio $\gamma/\beta$ goes up. Moreover, the unstable queues grow \textit{extremely} fast in comparison to the Polya or linear BPM ones, as expected. In fact, we were not able to perform experiments with values of $\gamma$ larger than $4$ or ratios $\gamma/\beta$ larger than 2, with a total of $T$ time units between $10$ and $100$ (in contrast to the $1000$ time units simulated for the other queues) because the queues would grow so fast that the computation time would explode, and the stability threshold value had to be carefully adjusted in consequence. Our conclusion is that unstable queues of this kind are absolutely intractable due to the accelerated growth. Lastly, sublinear queues (points above the black line) were always a hundred percent stable (such as the $(1,2)$ point) or very close to that proportion, which suggests that a homogeneous random service such as the Poisson service is enough to compensate for the slow-growth contagion.
    \item Setup III: BPM arrivals and Polya services (\cref{fig_bpm_polya}). The proportions are clearly not the same as in Setup II, but the overall behaviour with respect to the three possible shapes of the BPM process is similar. The only remarkable difference is that for all points located in the $\gamma=\beta$ line, the estimated proportion oscillates around $50\%$; notice that these cases correspond to arrivals with a linear mean value (BPM) and services with a linear mean value (Polya). The points corresponding to accelerated growth arrivals (under the line) show that very few stable queues were found in each sample, whereas the points corresponding to arrivals with sublinear growth (above the line) show that almost all queues were stable.
\end{itemize}

A remarkable conclusion of this analysis is that if we consider network traffic modeled as a BPM process, a smart strategy would be to aim at keeping the value of $\gamma/\beta$ under 1, an exact analogous to what the authors of the model found as an efficient epidemic control strategy \cite{CSFEpidemiologia,maci2021-covid19,PenaMorenoBarraza2022}.

\section{Conclusions}
\label{conclusions}
A review on the properties and characteristics of the Generalized Polya processes for the sake of their application in network traffic has been presented. The theory of queues with Polya  arrivals was also reviewed, and simulations of queues with that and a modified arrival rate presented in a previous publication were performed. The probability of unstable queues, what means traffic congestion, was analyzed from the experiments. The heavy-tailed property for the considered arrival rates was proved. We then remark as a consequence the potential usefulness of the GPP in order to model traffic in actual communication networks. 


\section*{Acknowledgment}

This work was supported by Universidad Nacional de Tres de Febrero, Pcia. de Buenos Aires, Argentina, under grant no. 80120230100018TF,  PICT-2018-04485 from the Agencia Nacional de Promoción Científica y Tecnológica, Argentina and Universidad Nacional de Hurlingham, under grant no. 80020230100012HU.



%

\bibliographystyle{IEEEtran}
\bibliography{biblio_main}

\end{document}